\documentclass{amsart}
\usepackage{amsmath,amssymb,amsthm}
\usepackage{mathabx,bbm,esint}
\usepackage{mathtools,tikz}
\usepackage{xcolor}
\usepackage{url,hyperref}
\hypersetup{colorlinks=false,pdfborder={0 0 0.6},
 linkbordercolor={1 0 0},citebordercolor={0 1 0},
 urlbordercolor={0 1 0},filebordercolor={0 1 0},
 pdftitle={A sharp L4/3 estimate for the maximal Bochner--Riesz operator in the plane},
 pdfauthor={Feilong Guo, Xiangyu Wang},bookmarksnumbered=true}

\numberwithin{equation}{section}
\newtheorem{theorem}{Theorem}[section]
\newtheorem{lemma}[theorem]{Lemma}
\newtheorem{proposition}[theorem]{Proposition}
\newtheorem{corollary}[theorem]{Corollary}
\newtheorem{conjecture}[theorem]{Conjecture}
\theoremstyle{definition}

\theoremstyle{remark}

\DeclareMathOperator{\supp}{supp}
\newcommand{\RR}{\mathbb R}
\newcommand{\TT}{\mathcal T}
\newcommand{\Sph}{\mathbb S^1}
\newcommand{\1}{\mathbbm 1}
\newcommand{\ind}{\1}
\newcommand{\abs}[1]{\lvert #1\rvert}
\newcommand{\norm}[1]{\lVert #1\rVert}
\newcommand{\cI}{\mathcal I}
\newcommand{\cD}{\mathcal D}
\newcommand{\oless}{\lessapprox}
\newcommand{\eps}{\varepsilon}
\newcommand{\dist}{\operatorname{dist}}
\newcommand{\sT}{\1^*_T}
\newcommand{\dens}{\frac{\lambda}{\abs T}}
\newcommand{\sumTj}{\sum_{T,j}}
\allowdisplaybreaks[2]

\begin{document}

\title[Sharp \(L^{4/3}\) Maximal Bochner--Riesz Plane]
{A sharp \(L^{4/3}\) estimate for the maximal Bochner--Riesz operator in the plane}

\author{Feilong Guo} \address{School of Mathematical Sciences, Dalian University of Technology} \email{feilongguo2022@163.com}

\author{Xiangyu Wang} \address{Department of Mathematics, University of Illinois Urbana-Champaign} \email{xy.w444@gmail.com}

\begin{abstract}
We prove that the maximal Bochner--Riesz operator \(T^\lambda_*\)
is bounded on \(L^{4/3}(\RR^2)\) whenever \(\lambda>1/8\), settling a conjecture of Tao for \(1<p\le\frac43\). The key ingredient is a radial local constancy principle that allows us to merge nearby radii. We combine this with the bilinear argument of Li--Wu and with Córdoba's argument for the planar Nikodym maximal function.
\end{abstract}
\maketitle

\section{Introduction}\label{sec:introduction}

For a function \(f\) on \(\RR^2\) and \(\lambda>0\), the
Bochner--Riesz means of order \(\lambda\) are defined by
\[
 T_t^\lambda f(x)=(2\pi)^{-2}\int_{\RR^2}
   \Bigl(1-\frac{\abs\xi^2}{t^2}\Bigr)_+^{\lambda}\widehat f(\xi)e^{ix\cdot\xi}\,d\xi,
 \qquad t>0,
\]
where \(\widehat f(\xi)=\int_{\RR^2}f(x)e^{-ix\cdot\xi}\,dx\).  A basic
question is for which \(p\) and \(\lambda\) one has
\(\lim_{t\to\infty}T^\lambda_tf(x)=f(x)\) for almost every \(x\in\RR^2\)
and every \(f\in L^p(\RR^2)\).  By a standard density argument, this
holds whenever the maximal operator
\(T_*^\lambda f=\sup_{t>0}\abs{T_t^\lambda f}\) is bounded on
\(L^p(\RR^2)\).

For \(p\ge2\), Carbery's \(L^4\) estimate \cite{Car83} and interpolation give the boundedness of \(T^\lambda_*\) on \(L^p(\RR^2)\) for \(\lambda>\max\{0,\frac12-\frac2p\}\), which is sharp.  For \(1<p<2\), Stein \cite{Ste58} proved the boundedness for \(\lambda>\frac1p-\frac12\), and Tao \cite{Tao98} showed that it requires \(\lambda\ge\max\{0, \frac3{2p}-1\}\).  He formulated the following conjecture.

\begin{conjecture}\label{conj:tao}
Let \(1<p<2\).  Then \(T^\lambda_*\) is bounded on \(L^p(\RR^2)\) for
every \(\lambda>\max\{0,\frac3{2p}-1\}\).
\end{conjecture}

Partial results were obtained by Tao \cite{Tao02}, Li--Wu \cite{LW20}, Gan--Wu \cite{GW} and Kim \cite{Kim}. In subsequent work, Li and Wu \cite{LW26} proved the conjecture for \(5/3\le p\le2\).

\subsection{Statement of the results} \label{sec:mainresults} 
In this paper we prove Conjecture~\ref{conj:tao} for \(1<p\le \frac43\).  

\begin{theorem}\label{thm:global}
For \(\lambda > \frac18\), we have
\[
\norm{T_*^\lambda f}_{L^{4/3}(\RR^2)}\lesssim\norm f_{L^{4/3}(\RR^2)}.
\]
\end{theorem}
Interpolation with the elementary estimate at \(p=1\) gives
Conjecture~\ref{conj:tao} for \(1<p\le\frac43\), and interpolation with
the estimate of \cite{LW26} at \(p=\frac53\) gives the region shown in
the figure below.

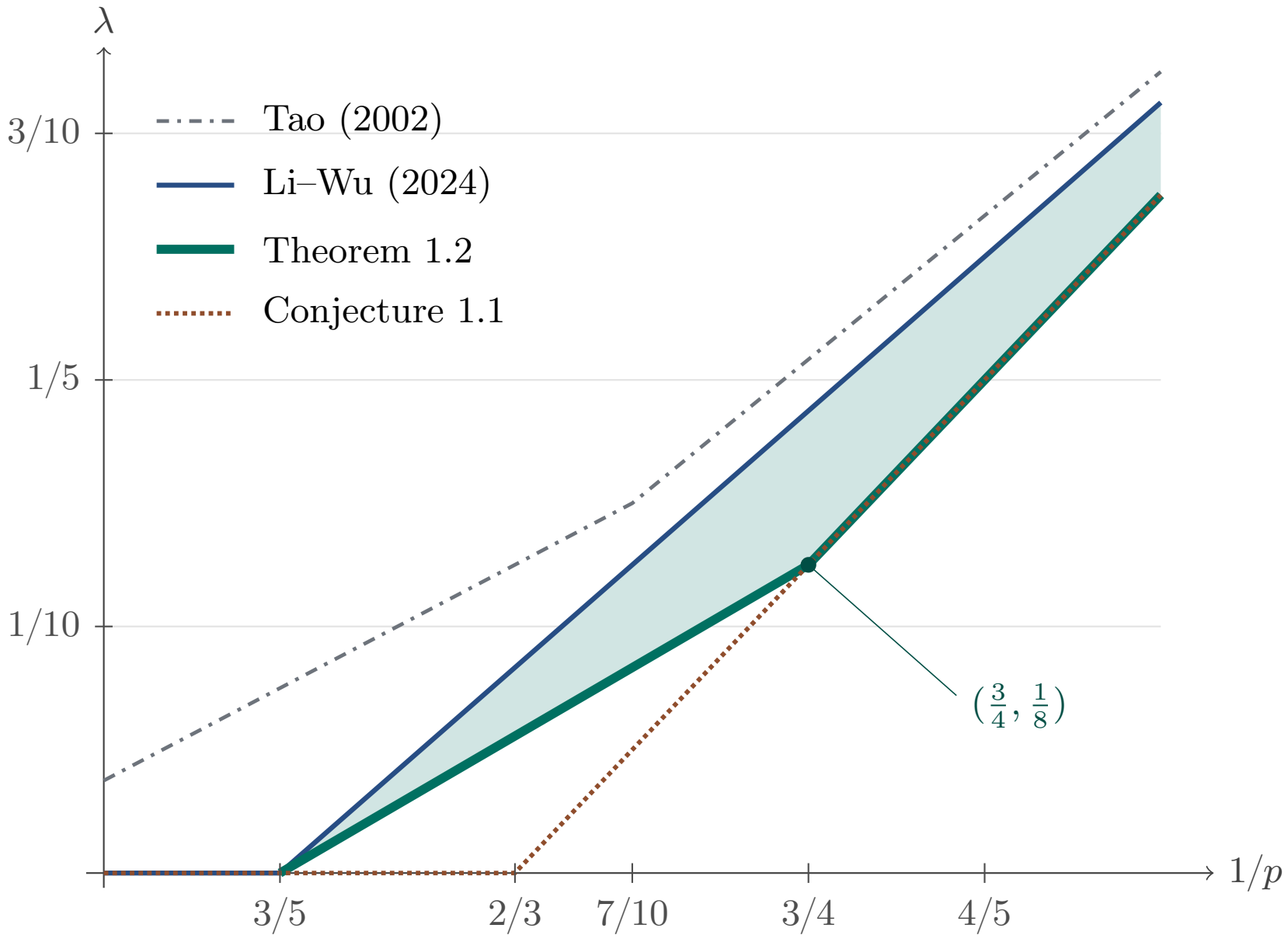
\begin{figure}[ht]
\centering
\begin{tikzpicture}[x=30cm,y=21cm,font=\small]
 \definecolor{LWblue}{RGB}{39,77,132}
 \definecolor{oldgray}{RGB}{109,115,123}
 \definecolor{draftgreen}{RGB}{0,112,97}
 \definecolor{taobrown}{RGB}{143,77,44}
 \foreach \v in {.1,.2,.3}{\draw[black!11] (.55,\v)--(.85,\v);}
 \fill[draftgreen!18] (.6,0)--(.75,.125)--(.85,.275)--(.85,.3125)--cycle;
 \draw[->,black!75] (.545,0)--(.865,0) node[right] {\(1/p\)};
 \draw[->,black!75] (.55,-.006)--(.55,.335) node[above] {\(\lambda\)};
 \draw[oldgray,line width=.9pt,dash dot] (.55,.0375)--(.7,.15)--(.85,{13/40});
 \draw[LWblue,line width=1.2pt] (.55,0)--(.6,0)--(.85,.3125);
 \draw[draftgreen,line width=2.2pt] (.6,0)--(.75,.125)--(.85,.275);
 \draw[taobrown,line width=1.1pt,densely dotted] (.55,0)--({2/3},0)--(.85,.275);
 \foreach \v/\lab in {.6/{3/5},.6667/{2/3},.7/{7/10},.75/{3/4},.8/{4/5}}{
   \draw[black!70] (\v,.004)--(\v,-.004) node[below] {\(\lab\)};}
 \foreach \v/\lab in {.1/{1/10},.2/{1/5},.3/{3/10}}{
   \draw[black!70] (.5525,\v)--(.5475,\v) node[left] {\(\lab\)};}
 \fill[draftgreen!70!black] (.75,.125) circle[radius=1.9pt];
 \draw[draftgreen!70!black,line width=.3pt] (.75,.125)--(.792,.072);
 \node[anchor=west,draftgreen!70!black] at (.792,.068) {\((\frac34,\frac18)\)};
 \begin{scope}[shift={(.565,.305)}]
  \draw[oldgray,line width=.9pt,dash dot] (0,0)--(.022,0);
  \node[anchor=west] at (.026,0) {Tao (2002)};
  \draw[LWblue,line width=1.2pt] (0,-.026)--(.022,-.026);
  \node[anchor=west] at (.026,-.026) {Li--Wu (2024)};
  \draw[draftgreen,line width=2.2pt] (0,-.052)--(.022,-.052);
  \node[anchor=west] at (.026,-.052) {Theorem~\ref{thm:global}};
  \draw[taobrown,line width=1.1pt,densely dotted] (0,-.078)--(.022,-.078);
  \node[anchor=west] at (.026,-.078) {Conjecture~\ref{conj:tao}};
 \end{scope}
\end{tikzpicture}
\par\vspace{\abovecaptionskip}
\begin{minipage}{\dimexpr\linewidth-2\captionindent\relax}
The new region in the $(1/p,\lambda)$-plane where boundedness of the maximal Bochner--Riesz operator is established by Theorem~\ref{thm:global} and interpolation.
\end{minipage}
\end{figure}

Following
\cite{LW26}, we fix \(R\ge2\) and a smooth function \(a\) supported in
\([-1,1]\), and for \(t>0\) we define the operator \(S_{t,R}\) by
\[
  \widehat{S_{t,R}f}(\xi)=a\bigl(R(t-\abs\xi)\bigr)\widehat f(\xi).
\]
By Tao's reduction and pigeonholing, Theorem~\ref{thm:global} follows
from the following local estimate. We refer to
\cite[Proposition 5.3]{Tao98} for the original argument,
\cite[Section 5]{LW20} for a detailed exposition, and
\cite[(4.2)]{Kim} for a formulation in terms of annular
multipliers.

\begin{theorem}\label{thm:local}
We have
\[
 \Bigl\lVert\sup_{1\le t\le2}\abs{S_{t,R}f}
 \Bigr\rVert_{L^{4/3}(B_R)}
 \oless R^{1/8}\norm f_{4/3}.
\]
\end{theorem}
Here and below, \(B_R\) is the ball of radius \(R\) centred at the
origin, and \(3B_R\) is the concentric ball of radius \(3R\). Let \(\{t_j\}\) be a family of \(R^{-1}\)-separated points of \([1,2]\), and let \(S_j=S_{t_j,R}\). By a standard discretization and linearization argument
(see \cite[Lemma 3.2]{LW26} and \cite[Lemma 4.3]{Kim}), it suffices to prove
the following proposition.

\begin{proposition}\label{prop:discrete}
Let \(E\subset 3B_R\) be measurable, \(\abs f\le\ind_E\)
and \(h>0\). Let \(F_j\subset B_R\) be pairwise disjoint
measurable sets such that \(\abs{S_jf}>h\) on \(F_j\),
and put \(F=\bigcup_j F_j\). Then
\[
    h^4\abs F^3\oless R^{1/2}\abs E^3.
\]
\end{proposition}

\subsection{Proof strategy}\label{sec:comparison}
For a fixed radius, the disjointness of caps offers a potential gain, which we refer to as angular orthogonality.  Similarly, the separation of the radii \(t_j\) offers another potential gain, which, following \cite{LW26}, we refer to as radial orthogonality.

Tao \cite{Tao02} proved that the \(L^2\) bound for \(\sup_{1\le t\le2}\abs{S_{t,R}f}\) improves by the factor \((q/R)^{1/2}\) when \(f\) is supported in a square of side \(q\) \cite[Proposition~2.1]{Tao02}, and combined this with a decomposition of \(E\) according to its density in squares, the \(L^4\) restriction estimate and an argument of C\'ordoba. His use of the \(L^4\) restriction estimate exploits angular orthogonality beyond \(L^2\). Li and Wu \cite{LW20} further exploited angular orthogonality
by applying the \(L^6\) decoupling inequality. Gan--Wu \cite{GW} and Kim \cite{Kim} developed weighted decoupling inequalities that yield additional gains. In subsequent work, Li and Wu~\cite{LW26} adopted a bilinear approach that captures the distribution of the sets \(F_j\) across different scales, thereby making fuller use of 
radial orthogonality.

Building on the approach of Li and Wu \cite{LW26}, we further exploit radial orthogonality. Our starting point is a pointwise version of Tao's observation \cite{Tao02} for each conic region: if \(f\) is supported in a square of side \(q\), then the part of \(S_{t,R}f(x)\) with frequencies in a conic region has essentially constant modulus on intervals of \(t\) of length \(1/q\).  In this form it can be combined with the tubes of \cite{LW26} and with a bilinear \(L^2\) estimate on the sets \(F_j\): the radii of a tube in an interval of length \(1/q\) are merged, and the squares of side \(q\) are counted along tubes.  

To illustrate the gain from merging radii, fix two squares
\(Q,Q'\) of side \(q\) and two caps \(\tau,\tau'\), and write
\[
 W(x,t)=S_{\tau,t}(f\ind_Q)(x)
 S_{\tau',t}(f\ind_{Q'})(x),
\]
where \(S_{\tau,t}\) denotes the angular restriction of
\(S_{t,R}\) to the cap \(\tau\).
Suppose that \(k\) radii \(t_1,\dots,t_k\) lie in a common
interval \(I\) of length \(R^{-\eps}/q\).
By radial local constancy,
\[
 W(x,t_j)
 \lesssim \frac1{\abs{I}} \int_{3I}\abs{W(x,t)}\,dt
 =:G(x),\qquad 1\le j\le k.
\]
Now let \(Y_1,\dots,Y_k\subset T\) be pairwise disjoint sets
of measure \(\mu\). We wish to estimate
\[
 \sum_{j=1}^k\int_{Y_j}\abs{W(x,t_j)}\,dx.
\]
Applying Cauchy--Schwarz separately on each \(Y_j\) and
using the full \(L^2(T)\) norm each time gives
\[
 \sum_{j=1}^k\int_{Y_j}\abs{W(x,t_j)}\,dx
 \lesssim\sum_{j=1}^k\abs{Y_j}^{1/2}\norm G_{L^2(T)}
 =k\mu^{1/2}\norm G_{L^2(T)}.
\]
On the other hand, merging the radii before applying
Cauchy--Schwarz gives
\[
 \sum_{j=1}^k\int_{Y_j}\abs{W(x,t_j)}\,dx
 \lesssim\int_{\bigcup_{j=1}^kY_j}G(x)\,dx
 \le(k\mu)^{1/2}\norm G_{L^2(T)},
\]
where we have used the disjointness of the \(Y_j\).
We thus gain a factor of \(k^{1/2}\).

The preceding argument concerns a fixed pair of input
squares \(Q,Q'\).  If each tube meets \(J\) squares
of side \(q\) occupied by \(E\), summing over all
pairs by Cauchy--Schwarz incurs a loss of \(J\) in
the estimate for \(h^2\abs F\).  Decreasing \(q\) allows us to merge more radii, but may also increase the loss from summing over
the input squares.  We use C\'ordoba's argument \cite{Cor77} for the planar Nikodym maximal function to compensate for this loss, gaining a factor of \(J^{-2}\) in the estimate for \(\abs F\) when \(q\sim\alpha R\).

We only use the angular orthogonality from the bilinear argument. Further progress towards Conjecture~\ref{conj:tao} in the range \(4/3<p<5/3\) may require better use of both orthogonalities at the same time.  We show that the narrow points already satisfy the estimate corresponding to \(p=3/2\), and we state a conjecture for the broad points which implies Conjecture~\ref{conj:tao} for all \(1<p<2\).

\subsection*{Organization of the paper}
Section~\ref{sec:preliminaries} contains some basic reductions, recalls
the bilinear argument of Li--Wu\cite{LW26}, and collects some standard estimates.
In Section~\ref{sec:radial} we prove the local constancy in the
radial direction and use it to merge nearby radii.
In Section~\ref{sec:mainproof} we count squares in tubes and complete
the proof. Section~\ref{sec:conj} concerns the exponent \(3/2\).

\subsection*{Acknowledgments} X.~Wang thanks Prof.~Xiaochun Li and Prof.~Shukun Wu for several helpful conversations.

\section{Preliminaries}\label{sec:preliminaries}
This section contains some standard reductions and estimates used in the proof of Proposition~\ref{prop:piece}.

\subsection{Regularization of \(E\)}\label{sec:reductions}
This is a simplified version of the regularization argument of Li and Wu \cite[Lemma~2.2]{LW26}. To ensure that each subsequent dyadic pigeonholing costs at most a factor of \(O(\log R)\), we first dispose of some elementary cases. 

By Young's inequality,
\[
 h\le \norm{S_jf}_\infty\lesssim R^{-1}\abs E,
\]
and \(\abs F\lesssim R^2\).  If \(\abs F\le R^{-4}\) or \(h\le R^{-4}\), Proposition~\ref{prop:discrete} follows directly from these two bounds. If \(\abs E\le R^{-3/2}\), they give
\[
 h^4\abs F^3\lesssim R^2\abs E^4
 \le R^{1/2}\abs E^3,
\]
which is again Proposition~\ref{prop:discrete}.  In the remaining case, \(h\), \(\abs E\) and \(\abs F\) lie between fixed powers of \(R\).

We next reduce to the case in which \(E\) is uniform at a fixed number
of scales.  For a power of two
\(q\ge1\), let \(\cD_q\) be the family of dyadic squares of side \(q\).
For a measurable
set \(A\), we say that a square \(Q\) is \emph{occupied} by
\(A\) if \(\abs{A\cap Q}>0\), and denote by \(N_q(A)\) the
number of squares in \(\cD_q\) occupied by \(A\).

Fix an integer \(m\ge2\) and set
\[
 r_i=2^{\lceil(i/m)\log_2 R\rceil},\qquad 0\le i\le m.
\]
Thus \(r_0=1\), \(r_m\sim R\), and
\(r_i\lesssim R^{1/m}r_{i-1}\) for \(1\le i\le m\).
For brevity, we write
\[
N_i(A)=N_{r_i}(A).
\]
We say that a measurable set \(E\subset3B_R\) is \emph{uniform} if, for
every \(0\le i\le m\), every square \(Q\in\cD_{r_i}\) occupied by \(E\)
satisfies
\begin{equation}\label{eq:uniform}
 \abs{E\cap Q} \sim \abs E/N_i(E) .
\end{equation}

By dyadic pigeonholing, we may assume that \(E\) is uniform.  Indeed,
for \(i=0,1,\dots,m\) in turn, we sort the squares of \(\cD_{r_i}\)
occupied by \(E\) according to the dyadic value of \(\abs{E\cap Q}\).
This gives \(O(\log R)\) classes, since the squares with
\(\abs{E\cap Q}\le R^{-10}\) are negligible.  As \(f\) is the sum of its
restrictions to these classes, one class accounts for a
\(\gtrsim(\log R)^{-1}\) fraction of \(F\), with \(h\) replaced by
\(h/(C\log R)\).  We keep the part of \(E\) in this class, still denote
it by \(E\), and replace \(f\) by \(f\ind_E\).  Since the squares are
nested, a later step does not affect the earlier ones.  In the end, for
each \(i\), the numbers \(\abs{E\cap Q}\) agree up to a factor of \(2\)
over the squares \(Q\in\cD_{r_i}\) occupied by \(E\), which gives
\eqref{eq:uniform}.

For a uniform set \(E\) we write \(N_i=N_i(E)\).  Then, for
all \(y\in\RR^2\) and \(0\le i\le k\le m\),
\begin{gather}
 N_k\le N_i ,\label{eq:Nmono}\\
 \abs{E\cap B(y,r_i)}\lesssim \abs E / N_i,\label{eq:Uball}\\
 \#\bigl\{Q'\in\cD_{r_i}:\ Q'\subset Q,\ \abs{E\cap Q'}>0\bigr\}\lesssim N_i / N_k
 \quad\text{if }Q\in\cD_{r_k},\ \abs{E\cap Q}>0.
 \label{eq:children}
\end{gather}

Thus Proposition~\ref{prop:discrete} follows from the following
proposition.
\begin{proposition}\label{prop:piece}
Let \(m\ge2\), let \(E\subset3B_R\) be a uniform set, let \(\abs f\le\ind_E\) and \(h>0\), let
\(F_j\subset B_R\) be pairwise disjoint measurable sets with
\(\abs{S_jf}>h\) on \(F_j\), and put \(F=\bigcup_jF_j\).  Then
\[
 h^4\abs F^3\lesssim_{m,\eps}R^{1/2+\eps+3/m}\abs E^3 .
\]
\end{proposition}

\subsection{Broad--narrow points and tubes}\label{sec:selection}
Following Li and Wu \cite{LW26}, we use a broad--narrow argument to organize the sets \(F_j\) into pieces associated with tubes of a common scale. 

\textbf{Caps and conic regions.}
We call an arc \(\tau\subset\Sph\) a \(\rho\)-cap if its length
is comparable to \(\rho\), and denote by
\[
 C_\tau=\{\xi\in\RR^2:\xi/\abs\xi\in\tau\}
\]
the conic region determined by \(\tau\). By a smooth partition
of unity and pigeonholing, we may assume that all multipliers
are supported in the conic region determined by a fixed arc
\(\sigma_0\) of length \(1/10\).  For each dyadic number
\(\rho\in[R^{-1/2},1]\), we fix a partition of \(\sigma_0\) into
\(\rho\)-caps.  All the caps \(\tau\), \(\tau'\) and \(\theta\) below are
taken from these partitions.

For a \(\rho\)-cap \(\tau\), let \(a_\tau\) be a smooth function,
homogeneous of degree zero and adapted to \(C_\tau\), whose \(k\)-th
angular derivative is \(O(\rho^{-k})\), and define \(S_{\tau,t}f\) by
\[
 \widehat{S_{\tau,t}f}=a_\tau\widehat{S_{t,R}f}.
\]
We write \(S_{\tau,j}=S_{\tau,t_j}\) and reserve the letter
\(\theta\) for caps of length comparable to \(R^{-1/2}\).
We denote by \(e(\tau)\) the unit vector at the centre of
\(\tau\) and by \(\tau^*\) the cap of length \(2(\log R)\rho\)
concentric with \(\tau\).

\textbf{Broad and narrow points.}
Fix \(x\in F_j\). For a dyadic number \(\alpha\in(R^{-1/2},1]\),
we say that \(x\) is \(\alpha\)-\emph{broad} if there exist
an \(\alpha\)-cap \(\tau\) and at least \(10\log\log R\)
distinct \(\alpha\)-caps \(\tau'\subset\tau^*\) such that
\[
 S_{\tau',j}f(x)
 \gtrapprox S_{\tau,j}f(x)
 \gtrapprox S_jf(x).
\]
Since the caps are drawn from a fixed partition, at least
one such \(\tau'\) satisfies \(\dist(\tau,\tau')\ge\alpha\).
We say that \(x\) is \emph{narrow} if there exists an
\(R^{-1/2}\)-cap \(\theta\) such that
\[
 S_{\theta,j}f(x)\gtrapprox S_jf(x).
\]

The following dichotomy follows from a standard
pigeonholing argument.

\begin{lemma}[{\cite[Lemma~4.3]{LW26}}]
Fix \(j\). Every point \(x\in F_j\) is either
\(\alpha\)-broad for some dyadic \(\alpha\in(R^{-1/2},1]\)
or narrow.
\end{lemma}

By pigeonholing, we may assume that \(F\) consists entirely
of either \(\alpha\)-broad points for a single value of
\(\alpha\) or narrow points.  In the narrow case we put
\(\alpha=R^{-1/2}\) and \(\tau=\theta\).

\textbf{Tubes.}  For an \(\alpha\)-cap \(\tau\), \(\TT_\tau\) denotes a finitely overlapping covering of \(\RR^2\) by rectangles \(T\) of dimensions \(\alpha R\times R\) whose long sides are parallel to \(e(\tau)\).  We call each \(T\) a tube. Define
\[
 w_T(x)=(1+d_T(x))^{-N},
 \qquad
 d_T(x)=\inf\{s\ge0:x\in(1+s)T\},
\]
where \(N\) is a sufficiently large constant.

For each \(T\in\TT_\tau\), we fix a smooth function \(\sT\) satisfying
\[
 \ind_T\lesssim\sT\lesssim_N w_T,
 \qquad
 \operatorname{supp}\widehat{\sT}\subset cT^*,
\]
where \(c>0\) is a sufficiently small absolute constant
and \(T^*\) is the rectangle centred at the origin with
side lengths \(R^{-1}\) and \((\alpha R)^{-1}\) in the
directions \(e(\tau)\) and \(e(\tau)^\perp\), respectively.

For each \(x\in F_j\), choose a corresponding \(\alpha\)-cap
\(\tau(x)\) and set
\[
 F_{\tau,j}=\{x\in F_j:\tau(x)=\tau\}.
\]
For \(T\in\TT_\tau\) let
\[
 T_j=F_{\tau,j}\cap T .
\]
By dyadic pigeonholing, there are numbers \(\lambda>0\) and
\(\nu\ge1\), a subfamily
of each \(\TT_\tau\), which we still call \(\TT_\tau\), and for every
\(T\) in it a set \(J_T\) of indices, with the following properties. 
We write \(\TT=\bigcup_\tau\TT_\tau\), and \(\sumTj\) for the sum over
all \(\alpha\)-caps \(\tau\), all
\(T\in\TT_\tau\) and all \(j\in J_T\).
\begin{enumerate}
\item[(S1)] \(\abs{T_j}\sim\lambda\) for all \(T\in\TT\) and
 \(j\in J_T\).
\item[(S2)] \(\#J_T\sim\nu\) for every \(T\in\TT\).  Since the sets
 \(T_j\subset T\), \(j\in J_T\), are disjoint,
 \begin{equation}\label{eq:nu}
  \lambda\nu\lesssim\abs T=\alpha R^2 .
 \end{equation}
\item[(S3)] \(\sumTj\abs{T_j}\gtrapprox\abs F\).
\item[(S4)] If \(T\in\TT_\tau\), \(j\in J_T\) and \(x\in T_j\), then
 \(S_{\tau,j}f(x)\gtrapprox h\).  If, in addition, \(\alpha>R^{-1/2}\), there
 is an \(\alpha\)-cap \(\tau'\subset\tau^*\), depending on \(x\), with
 \(\dist(\tau,\tau')\ge\alpha\) and \(S_{\tau',j}f(x)\gtrapprox h\).
\end{enumerate}
By the standard wave packet heuristic, the kernel of \(S_{\tau,j}\) is concentrated on a rectangle of dimensions \(\alpha R\times R\) centred at the origin, with its long side parallel to \(e(\tau)\). Consequently, on each tube \(T\in\TT_\tau\), \(S_{\tau,j}f\) depends essentially only on the restriction of \(f\) to a neighbourhood of \(T\) of comparable size.

\subsection{Some standard estimates} We record some standard estimates for the operators \(S_{\tau,t}\) used in the rest of the paper.

\begin{lemma}[A bilinear estimate]\label{lem:bilinear}
Let \(1/8\le t\le8\) and \(R^{-1/2}\le\alpha\le1\).
Let \(\tau,\tau'\) be two \(\alpha\)-caps contained in
\(\sigma_0\) and satisfying
\(\dist(\tau,\tau')\ge\alpha\).
For \(\sigma\in\{\tau,\tau'\}\), define the thickened
annular sector
\[
 A_\sigma=\left\{\xi\in\RR^2:
 \bigl|\abs\xi-t\bigr|\le CR^{-1}\log R,\quad
 \dist\left(\xi / \abs\xi,\sigma\right)
 \le \alpha/4\right\}.
\]
Suppose that \(g_1,g_2\in L^2(\RR^2)\) satisfy
\[
 \operatorname{supp}\widehat {g_1}\subset A_\tau,
 \qquad
 \operatorname{supp}\widehat{g_2}\subset A_{\tau'}.
\]
Then
\[
 \norm{g_1g_2}_2
 \oless R^{-1}\alpha^{-1/2}\norm {g_1}_2\norm{g_2}_2.
\]
\end{lemma}
While the bilinear argument of Li--Wu \cite[Section~3.3]{LW26} exploits both radial and angular orthogonality, this bilinear estimate below uses only angular orthogonality.
\begin{proof}[Proof of Lemma~\ref{lem:bilinear}]
We decompose \(g_1\) and \(g_2\) into wave packets at scale
\(R^{-1/2}(\log R)^{1/2}\), writing
\[
 g_1=\sum_{T\in\TT_1}g_{1,T}, \qquad
 g_2=\sum_{T\in\TT_2}g_{2,T}.
\]
By \(L^2\) almost orthogonality and finite overlap,
\begin{equation}\label{transform}
 \norm{g_1g_2}_2^2
 \lesssim\sum_{(T_1,T_2)\in\TT_1\times\TT_2}
 \norm{g_{1,T_1}g_{2,T_2}}_2^2.
\end{equation}
Since \(\dist(\tau,\tau')\ge\alpha\), we have
\(\abs{T_1\cap T_2}\oless R/\alpha\) for every
\((T_1,T_2)\in\TT_1\times\TT_2\).
Hence, by local constancy,
\[
 \norm{g_{1,T_1}g_{2,T_2}}_2^2
 \oless R^{-2}\alpha^{-1}
 \norm{g_{1,T_1}}_2^2\norm{g_{2,T_2}}_2^2.
\]
Combining this with \eqref{transform} and using Plancherel's theorem yields the desired estimate.
\end{proof}

\begin{lemma}[Kernel estimates]\label{lem:kernel}
Let \(\omega\) be a \(\rho\)-cap with centre \(e\),
\(R^{-1/2}\le\rho\le1\), and let \(b\) be a bump function on \(\Sph\)
supported in \(\omega\). Suppose that \(A\) is a smooth function supported in \([-2,2]\), and \(\chi_1\) is a smooth
function on \((0,\infty)\) with bounded derivatives. Let
\(1/8\le t\le8\) and
\[
 K(z)=\int_{\RR^2}b(\xi/\abs\xi)\,A\bigl(R(t-\abs\xi)\bigr)\chi_1(\abs\xi)e^{iz\cdot\xi}\,d\xi .
\]
For \(z\ne0\) let \(\varphi(z)\) be the distance on \(\Sph\) from
\(\omega\) to the pair of points \(\pm z/\abs z\).  Then, uniformly in
\(t\),
\begin{enumerate}
\item[\textup{(i)}] \(K(z)\lesssim R^{-1}\min\{\rho,(1+\abs z)^{-1/2}\}\),
\item[\textup{(ii)}] \(K(z)\lesssim_N R^{-1}\rho\,(1+\rho\abs z\varphi(z))^{-N}\)
 if \(\varphi(z)\ge\rho\),
\item[\textup{(iii)}] \(K(z)\lesssim_N R^{-1}\rho\,(\abs z/R)^{-N}\).
\end{enumerate}
In particular, if \(T_0\) is the rectangle of dimensions
\(\rho R\times R\) centred at the origin with long side parallel to
\(e\), then \(K(z)\lesssim_N R^{-N}(1+\abs z)^{-3}\) for
\(z\notin R^\eps T_0\).
\end{lemma}

\begin{proof}
We first prove (iii). By a smooth partition of unity,
decompose \(\omega\) into \(R^{-1/2}\)-caps \(\theta\)
and write \(K=\sum_\theta K_\theta\) accordingly.
Each \(K_\theta\) is a wave packet centred at the origin,
of dimensions \(R^{1/2}\times R\) and amplitude \(O(R^{-3/2})\).
More precisely, rescaling yields
\[
 K_\theta(z)
 \lesssim_N R^{-3/2}
 \left(1+\frac{\abs{z\cdot e(\theta)}}{R}
 +\frac{\abs{z\cdot e(\theta)^\perp}}{R^{1/2}}\right)^{-N}.
\]
Since \(\angle(e(\theta),e)\lesssim\rho\), we have
\[
 z\cdot e^\perp
 \lesssim \abs{z\cdot e(\theta)^\perp}
 +\rho\abs{z\cdot e(\theta)},\qquad
 \abs{z\cdot e}
 \le \abs z
 \le \abs{z\cdot e(\theta)}
 +\abs{z\cdot e(\theta)^\perp}.
\]
Together with the fact that \(\rho R\ge R^{1/2}\),
these inequalities show that each wave packet is
essentially supported in \(CT_0\).
Summing over the \(O(\rho R^{1/2})\) caps \(\theta\)
therefore gives
\[
 K(z)
 \lesssim_N R^{-1}\rho
 \left(1+\frac{\abs{z\cdot e}}{R}
 +\frac{\abs{z\cdot e^\perp}}{\rho R}\right)^{-N}.
\]
This proves (iii) and the last assertion of the lemma.

To prove (i) and (ii), we choose the scale of the wave
packet decomposition according to the distance from
the origin. Fix \(z\ne0\) and decompose \(\omega\) into
caps \(\sigma\) of length \(\beta=\min\{\rho,\abs z^{-1/2}\}\).
We claim that
\begin{equation}\label{eq:kernel-packet}
 K_\sigma(z)
 \lesssim_N R^{-1}\beta
 (1+\beta\abs{z\cdot e(\sigma)^\perp})^{-N}.
\end{equation}
Indeed, writing
\[
\xi=s\bigl(\cos(\beta u)e(\sigma)+\sin(\beta u)e(\sigma)^\perp\bigr),
\]
we have
\[
 z\cdot\xi
 =s z\cdot e(\sigma)
 +s\beta u z\cdot e(\sigma)^\perp
 +O(\beta^2\abs z).
\]
Since \(\beta^2\abs z\le1\), the error term and all its
derivatives in \(u\) are uniformly bounded on the support
of the amplitude. Thus \eqref{eq:kernel-packet} follows
by integration by parts in \(u\).

If \(\beta=\rho\), (i) follows immediately.
Otherwise, the wave packets have width \(\abs z^{1/2}\)
at scale \(\abs z\). Since they all pass through the
origin and their directions are \(\abs z^{-1/2}\)-separated,
they have bounded overlap at distance \(\abs z\) from
the origin. Hence, summing \eqref{eq:kernel-packet}
over \(\sigma\), we obtain \(K(z)\lesssim R^{-1}\abs z^{-1/2}\), which proves (i).

Finally, if \(\varphi(z)\ge\rho\), then
\[
z\cdot e(\sigma)^\perp\gtrsim\abs z\varphi(z)
\] for every \(\sigma\). Summing \eqref{eq:kernel-packet} with \(2N\) in place of \(N\), we obtain
\[
 K(z)
 \lesssim_N R^{-1}\rho
 (1+\beta\abs z\varphi(z))^{-2N}\lesssim R^{-1}\rho
 (1+\rho\abs z\varphi(z))^{-N},
\]
where the last inequality follows from the choice of
\(\beta\) and the assumption \(\varphi(z)\ge\rho\).
This proves (ii).
\end{proof}

\section{Radial local constancy and merging of radii}\label{sec:radial}
This section contains the main ingredients of the proof.  In
Section~\ref{sec:locconst} we prove the local constancy in \(t\)
described in Section~\ref{sec:comparison}, and in
Section~\ref{sec:mergeest} we use it to merge nearby radii, which gives a
bound for \(h^2\abs F\).

To extend \(S_{\omega,t}\) to all real \(t\), choose a cutoff
\(\chi\in C_c^\infty((1/4,4))\) equal to \(1\) on \([1/2,3]\).
For each cap \(\omega\), let \(\widetilde S_{\omega,t}\) be the
Fourier multiplier operator with symbol
\[
a_\omega(\xi)\chi(\abs{\xi})a(R(t-\abs{\xi})).
\]
We have
\(\widetilde S_{\omega,t}=S_{\omega,t}\) when \(1\le t\le2\), and
\(\widetilde S_{\omega,t}=0\) when \(t\notin[1/8,8]\).

For an \(\alpha\)-cap \(\tau\), let \(K_t^\tau\) denote the kernel \(K\)
defined in Lemma~\ref{lem:kernel} with \(b=\abs{a_{\tau^*}}^2\),
\(A=\abs{a}^2\), and \(\chi_1=\chi^2\). Now we have
\begin{equation}\label{eq:L2kernel}
\norm{\widetilde S_{\tau^*,t}u}_2^2=c\iint K^\tau_t(y-z)u(z)\overline{u(y)}\,dy\,dz.
\end{equation}
Since the angular support of the multiplier lies in \(\tau^*\cap\sigma_0\),
we may take \(\rho\sim\min\{\alpha\log R,1\}\).

\subsection{Local constancy in the radial direction}\label{sec:locconst}
If \(g\) is supported in a square
of side \(q\), then \(\abs{\widetilde S_{\tau,t}g(x)}\)
oscillates in \(t\) at an effective frequency of \(O(q)\),
even though \(\widetilde S_{\tau,t}g(x)\) itself may oscillate
at much higher frequencies. The following lemma formalizes this assertion, which gives a more precise description of the oscillation than the usual local constancy principle.

\begin{lemma}\label{lem:locconst}
Let \(\tau\) be an \(\alpha\)-cap, let \(q\ge1\), and let \(g\in L^1\) be
supported in a square of side \(q\) with centre \(c\).  For every
\(x\in\RR^2\) there is a real number \(\varrho=\varrho(x,c,\tau)\) such
that, for every integer \(n\ge0\),
\[
 \sup_{t\in\RR}\bigl\lvert(\partial_t-i\varrho)^n\,\widetilde S_{\tau,t}g(x)\bigr\rvert
 \lesssim_n \frac\alpha R\,q^n\norm g_1 .
\]
\end{lemma}
For instance, consider \(U(t)=e^{iRt}(2+\cos(qt))\) with \(1\le q\ll R\). While \(U\) oscillates at frequencies comparable to \(R\), its modulus oscillates at frequency \(q\), and indeed
\(\abs{(\partial_t-iR)^n U(t)}\le q^n\) for every \(n\ge1\). 
\begin{proof}[Proof of Lemma~\ref{lem:locconst}]
Put \(g_c(y)=g(c+y)\) and write \(\xi=r\omega(u)\), where
\[
\omega(u)=(\cos(\psi_0+\delta u),\sin(\psi_0+\delta u)),
\]
\(\abs u\le1\). By the angular localization in Section~\ref{sec:selection},
we may choose \(\psi_0\) and \(\delta\sim\alpha\), \(\delta\le1/5\), so that
\(a_\tau(\omega(u))\) is supported in \(\abs u\le1/2\).
Then
\[
 \widetilde S_{\tau,t}g(x)=\mathcal S_A(t):=\frac{\delta}{(2\pi)^2}\int_{-1}^1\!\int_0^\infty
 a(R(t-r))\,e^{ir\phi(u)}A(r,u)\,dr\,du,
\]
where
\[
 \phi(u)=(x-c)\cdot\omega(u),\qquad
 A(r,u)=r\chi(r)\,a_\tau(\omega(u))\,\widehat{g_c}(r\omega(u)).
\]
The function \(A\) is smooth with compact support in
\((1/4,4)\times(-1,1)\).  Since \(\supp g_c\subset B(0,q)\) and the rescaled angular cutoff has
uniformly bounded derivatives, differentiation under the Fourier integral gives
\begin{equation}\label{eq:Aderivs}
 \partial_r^j\partial_u^k A(r,u)
 \lesssim_{j,k}q^{j+k}\norm g_1 .
\end{equation}

Since \(\delta\sim\alpha\) and
\[
\int_\RR\abs{a(R(t-r))}\,dr=R^{-1}\norm a_1,
\] we have
\begin{equation}\label{eq:SB}
 \sup_{t\in\RR}\abs{\mathcal S_A(t)}\lesssim\frac\alpha R\norm A_\infty ,
\end{equation}
and the same bound holds with \(A\) replaced by any bounded function.
Together with
\eqref{eq:Aderivs}, this proves the lemma for \(n=0\).

To estimate the derivatives in \(t\), we use that
\[
\partial_t[a(R(t-r))]=-\partial_r[a(R(t-r))].
\]  
An integration by parts in \(r\) gives
\[
 \partial_t\mathcal S_A=\mathcal S_{\partial_rA}+\mathcal S_{i\phi A}.
\]
The first term is \(\lesssim \alpha R^{-1} q\norm g_1\) by
\eqref{eq:SB} and \eqref{eq:Aderivs}, as required for \(n=1\).  For the
second term, \eqref{eq:SB} only gives the bound
\(\alpha R^{-1}\abs{x-c}\norm g_1\), because \(\phi(u)\) can be
comparable to \(\abs{x-c}\), and \(\abs{x-c}\) may be much larger than
\(q\).  If \(\phi\) were equal to a constant \(\varrho\), the second term
would be \(i\varrho\,\mathcal S_A\), and we would have
\[
(\partial_t-i\varrho)\mathcal S_A=\mathcal S_{\partial_rA}.
\]  
In general \(\phi\) depends on \(u\), and we argue as follows.  Suppose
that \(\varrho\) is a real number and \(b\) is a smooth function on
\([-1,1]\) such that
\begin{equation}\label{eq:rho}
 \phi(u)-\varrho=b(u)\phi'(u),\qquad
 \norm b_{C^k([-1,1])}\lesssim_k1\quad(k\ge0).
\end{equation}
Then
\[
i(\phi(u)-\varrho)\,e^{ir\phi(u)}=r^{-1}b(u)\,\partial_u[e^{ir\phi(u)}].
\]
Since \(a(R(t-r))\) does not depend on \(u\), an integration by parts in
\(u\) gives
\[
\mathcal S_{i(\phi-\varrho)A}=-\mathcal S_{r^{-1}\partial_u(bA)},
\] 
and hence
\begin{equation}\label{eq:step}
 (\partial_t-i\varrho)\mathcal S_A=\mathcal S_{\mathcal V A},
 \qquad \mathcal V A=\partial_rA-r^{-1}\partial_u(bA).
\end{equation}
The derivation of \eqref{eq:step} uses only that \(A\) is smooth with
compact support in \((1/4,4)\times(-1,1)\).  Since \(\mathcal VA\)
has the same property, we may apply \eqref{eq:step} with
\(\mathcal V^kA\) in place of \(A\), and by induction
\[
(\partial_t-i\varrho)^n\mathcal S_A=\mathcal S_{\mathcal V^nA}.
\]
By \eqref{eq:rho}, the coefficients \(r^{-1}b\) and \(r^{-1}b'\) of
\(\mathcal V\) and all their derivatives are bounded on the support of
\(A\).  Since \(q\ge1\), \eqref{eq:Aderivs} therefore gives
\(\norm{\mathcal V^n A}_\infty\lesssim_n q^n\norm g_1\), and
\eqref{eq:SB} yields
\[
 \sup_t\abs{(\partial_t-i\varrho)^n\widetilde S_{\tau,t}g(x)}
 =\sup_t\abs{\mathcal S_{\mathcal V^n A}(t)}
 \lesssim_n\frac{\alpha}{R}q^n\norm g_1 ,
\]
which is the estimate of the lemma.

It remains to find \(\varrho\) and \(b\) satisfying \eqref{eq:rho}.
If \(x=c\), take \(b=\varrho=0\). Otherwise, with \(D=\abs{x-c}\),
write 
\[
\phi(u)=\sigma D\cos(\delta(u-u_*)),
\] 
where \(\sigma=\pm1\) and \(u_*\) is a critical point of \(\phi\) nearest to
\(0\), so \(\delta\abs{u_*}\le\pi/2\).

If \(\abs{u_*}\le2\), we take for \(\varrho\) the critical value
\(\phi(u_*)=\sigma D\), which removes the singularity of
\((\phi-\varrho)/\phi'\) at \(u_*\).  By the half-angle identities,
\[
 b(u)=\frac{\phi(u)-\varrho}{\phi'(u)}
 =\delta^{-1}\tan\frac{\delta(u-u_*)}{2}.
\]
The bounds in \eqref{eq:rho} follow from \(\abs{u-u_*}\le3\) and
\(\delta\le1/5\).

If \(\abs{u_*}>2\), take \(\varrho=\phi(0)\) and
\(b=(\phi-\phi(0))/\phi'\). Since \(u-u_*\sim u_*\)
and \(\delta\abs{u-u_*}\le\pi/2+\delta\) on \([-1,1]\), we have
\[
 \phi'(u)\sim D\delta^2u_*,\qquad
 \abs{\phi^{(k)}(u)}\le D\delta^2\quad(k\ge2).
\]
Thus \(p=\phi'/(D\delta^2\abs{u_*})\) satisfies \(p\sim1\)
and has uniformly bounded derivatives of every order. Writing
\[
b(u)=p(u)^{-1}\int_0^u p(v)\,dv
\] 
proves \eqref{eq:rho}.
\end{proof}
We now turn the derivative bounds in Lemma~\ref{lem:locconst}
into a local averaging estimate that will allow us to merge
nearby radii in Section~\ref{sec:mergeest}.
\begin{corollary}\label{cor:locconst}
Let \(\tau,\tau'\) be \(\alpha\)-caps, let \(q\ge1\), and
let \(g,g'\in L^1\) be supported in squares \(Q\) and \(Q'\) of side
\(q\).  For \(x\in\RR^2\) put
\(W(t)=\widetilde S_{\tau,t}g(x)\,\widetilde S_{\tau',t}g'(x)\), and let
\(\ell_0=R^\eps q\).  Then, for all \(t_0\in\RR\) and \(N>0\),
\[
 W(t_0)\lesssim_N \ell_0\int_{\abs{t-t_0}\le1/\ell_0}\abs{W(t)}\,dt
 +R^{-N}\norm g_1\norm{g'}_1 .
\]
In particular,
\[
 W(t_0)\lesssim_N \ell_0\int_\RR
 \frac{\abs{W(t)}}{(1+\ell_0\abs{t-t_0})^{N}}\,dt
 +R^{-N}\norm g_1\norm{g'}_1 .
\]
\end{corollary}

\begin{proof}
Let \(\varrho\) and \(\varrho'\) be given by Lemma~\ref{lem:locconst}
for \((g,\tau)\) and \((g',\tau')\), respectively, and put
\(Z(t)=e^{-i(\varrho+\varrho')t}W(t)\).
Then \(\abs Z=\abs W\), and Lemma~\ref{lem:locconst} together
with Leibniz's rule gives
\begin{equation}\label{eq:Zn}
 \norm{Z^{(n)}}_\infty
 \lesssim_n q^n\norm g_1\norm{g'}_1
 \qquad(n\ge0).
\end{equation}
Fix an integer \(n>N/\eps\) and let \(P\) be the Taylor polynomial
of \(Z\) of degree \(n-1\) at \(t_0\).
On \(I=[t_0-\ell_0^{-1},t_0+\ell_0^{-1}]\), Taylor's theorem
and \eqref{eq:Zn} yield
\begin{equation}\label{ZPerror}
 \norm{Z-P}_{L^\infty(I)}
 \lesssim_n \Bigl(\frac q{\ell_0}\Bigr)^n\norm g_1\norm{g'}_1
 \le R^{-N}\norm g_1\norm{g'}_1.
\end{equation}

Since \(p\mapsto\int_{-1}^1\abs p\) is a norm on the finite-dimensional
space of polynomials of degree less than \(n\), we have
\(p(0)\lesssim_n\int_{-1}^1\abs p\) for every such \(p\).  Applying this
to \(p(s)=P(t_0+s/\ell_0)\) and using \eqref{ZPerror}, we obtain
\[
 \abs{W(t_0)}=\abs{P(t_0)}
 \lesssim_n\ell_0\int_I\abs{P(t)}\,dt \lesssim_n \ell_0\int_I\abs{W(t)}\,dt
 +R^{-N}\norm g_1\norm{g'}_1.
\]
The weighted estimate follows since
\(1+\ell_0\abs{t-t_0}\le2\) on \(I\).
\end{proof}

\subsection{Merging radii}\label{sec:mergeest}
We now use Corollary~\ref{cor:locconst} to treat the radii \(t_j\),
\(j\in J_T\), of a tube \(T\) that lie in a common interval of length
\(1/q\) as a single radius (see Section~\ref{sec:comparison}).

For a power of two \(q\ge1\) and a tube \(T\in\TT\), let
\[
 \cD_q(T)=\{Q\in\cD_q:\ \abs{Q\cap E\cap R^\eps T}>0\}.
\]
Define the
\emph{local energy integral}
\begin{equation}\label{eq:Iq}
 \cI_q=\sup_{y\in\RR^2}\int_{E\cap B(y,2q)}
 \Bigl[(1+\abs{y-z})^{-1/2}+\min\{1,(\alpha\abs{y-z})^{-1}\}\Bigr]dz .
\end{equation}
Roughly, \(\cI_q\) measures how much a single square \(Q\) can contribute to \(h^2|F|\).
\begin{proposition}\label{prop:mergeE}
Let \(q\in[1,2R]\) be a power of \(2\), and suppose that
\(\#\cD_q(T)\le J\) for every \(T\in\TT\).  Then
\begin{equation}\label{eq:mergeE}
 \bigl(h^2\abs F\bigr)^2\oless\frac q{R^2}\,J^2\abs E^2\,\min\{\cI_q,q\} .
\end{equation}
\end{proposition}

\begin{proof}
Put \(f_Q=f\ind_Q\) for \(Q\in\cD_q\), and fix \(T\in\TT_\tau\).  Since
\(f-\sum_{Q\in\cD_q(T)}f_Q\) vanishes almost everywhere on
\(R^\eps T\), Lemma~\ref{lem:kernel} gives, for every \(\alpha\)-cap
\(\tau'\subset\tau^*\), every \(j\) and every
\(x\in T\),
\begin{equation}\label{eq:expand}
 S_{\tau',j}f(x)=\sum_{Q\in\cD_q(T)}S_{\tau',j}f_Q(x)+O(R^{-N}).
\end{equation}

\textbf{Case \(\alpha>R^{-1/2}\).}  There are \(O(\log R)\)
possible positions of the cap \(\tau'\) in (S4) relative to \(\tau\).
We fix one of them, and we let \(Y_j\subset T_j\) be the set of points
at which (S4) holds with this cap \(\tau'\).  For \(Q,Q'\in\cD_q(T)\)
we put
\[
 W_{Q,Q'}(x,t)=\widetilde S_{\tau,t}f_Q(x)\,\widetilde S_{\tau',t}f_{Q'}(x).
\]
By (S4) and \eqref{eq:expand},
\begin{equation}\label{eq:merge1}
 h^2\sum_{j\in J_T}\abs{Y_j}\oless\sum_{Q,Q'\in\cD_q(T)}\ \sum_{j\in J_T}
 \int_{Y_j}\abs{W_{Q,Q'}(x,t_j)}\,dx+O(R^{-N}).
\end{equation}

\textbf{Merging of radii.}  Fix \(Q,Q'\in\cD_q(T)\).  By
Corollary~\ref{cor:locconst}, up to an error \(O(R^{-N})\), we have
\begin{equation}\label{eq:merge2}
 \sum_{j\in J_T}\int_{Y_j}\abs{W_{Q,Q'}(x,t_j)}\,dx
 \lesssim\ell_0\int_\RR\int_T\abs{W_{Q,Q'}(x,t)}\,\Omega_t(x)\,dx\,dt,
\end{equation}
where
\(\Omega_t=\sum_{j\in J_T}(1+\ell_0\abs{t-t_j})^{-N}\ind_{Y_j}\).
Since the sets \(Y_j\) are pairwise disjoint and
\(\abs{Y_j}\le\abs{T_j}\lesssim\lambda\), we have
\begin{equation}\label{eq:Omega0}
 \norm{\Omega_t}_2^2=\sum_{j\in J_T}\frac{\abs{Y_j}}{(1+\ell_0\abs{t-t_j})^{2N}}
 \lesssim\lambda\,\omega_T(t),
\end{equation}
where 
\[
\omega_T(t)=\sum_{j\in J_T}(1+\ell_0\abs{t-t_j})^{-2N}.
\]

\textbf{The bilinear estimate at a fixed radius.}  Let
\(\frac18\le t\le8\).  Since \(\supp\widehat{\sT}\subset cT^*\) and
\(\tau'\subset\tau^*\), the functions \(\sT\widetilde S_{\tau,t}f_Q\) and
\(\sT\widetilde S_{\tau',t}f_{Q'}\) satisfy the hypotheses of
Lemma~\ref{lem:bilinear}.  Thus, as \(\ind_T\lesssim\sT\lesssim w_T\) and
\(\abs T=\alpha R^2\),
\begin{equation}\label{bilineargain}
\begin{aligned}
 \norm{\ind_TW_{Q,Q'}(\cdot,t)}_2
 &\lesssim\norm{(\sT\widetilde S_{\tau,t}f_Q)(\sT\widetilde S_{\tau',t}f_{Q'})}_2\\
 &\oless\abs T^{-1/2}\norm{w_T\widetilde S_{\tau,t}f_Q}_2
 \norm{w_T\widetilde S_{\tau',t}f_{Q'}}_2 .
\end{aligned}
\end{equation}
Choosing \(a_{\tau^*}\equiv1\) on \(\supp a_{\tau'}\),
we may write
\[
 \widetilde S_{\tau',t}f_{Q'}
 =K*\widetilde S_{\tau^*,t}f_{Q'},
\]
where \(\widehat K\) is the product of \(a_{\tau'}\)
and a fixed smooth radial cutoff supported away from
the origin and equal to \(1\) on \(\supp\chi\).
Since \(K\) is essentially supported in a rectangle of dimensions
\(O(\alpha^{-1})\times O(1)\) and \(\alpha^{-1}<\alpha R\), we have
\[
 \int_{\RR^2}\abs{K(z)}
 \Bigl(1+\frac{\abs z}{\alpha R}\Bigr)^N\,dz
 \le\int_{\RR^2}\abs{K(z)}(1+\alpha\abs z)^N\,dz
 \lesssim_N1.
\]
Moreover, by the definition of \(w_T\),
\[
 w_T(x)\lesssim_N w_T(x-z)
 \Bigl(1+\frac{\abs z}{\alpha R}\Bigr)^N.
\]
Combining these two observations with Young's inequality,
we obtain
\[\begin{aligned}
 \norm{w_T\widetilde S_{\tau',t}f_{Q'}}_2
 &=\norm{w_T\bigl(K*\widetilde S_{\tau^*,t}f_{Q'}\bigr)}_2\\
 &\lesssim_N
 \Bigl(\int_{\RR^2}\abs{K(z)}
 \Bigl(1+\frac{\abs z}{\alpha R}\Bigr)^N\,dz\Bigr)
 \norm{w_T\widetilde S_{\tau^*,t}f_{Q'}}_2\\
 &\lesssim_N\norm{w_T\widetilde S_{\tau^*,t}f_{Q'}}_2,
\end{aligned}\]
and similarly for \(\widetilde S_{\tau,t}f_Q\). Hence
\begin{equation}\label{eq:bilt}
 \norm{\ind_TW_{Q,Q'}(\cdot,t)}_2\oless\abs T^{-1/2}
 \norm{w_T\widetilde S_{\tau^*,t}f_Q}_2\norm{w_T\widetilde S_{\tau^*,t}f_{Q'}}_2 ,
\end{equation}
while \(W_{Q,Q'}(\cdot,t)=0\) for all other \(t\).  We put
\begin{equation}\label{defAT}
 A_T(t)=\sum_{Q\in\cD_q(T)}\norm{w_T\widetilde S_{\tau^*,t}f_Q}_2^2 .
\end{equation}
By the Cauchy--Schwarz inequality,
\(\sum_{Q,Q'}\norm{w_T\widetilde S_{\tau^*,t}f_Q}_2\norm{w_T\widetilde S_{\tau^*,t}f_{Q'}}_2
\le J\,A_T(t)\).  Combining \eqref{eq:merge1}, \eqref{eq:merge2}, the
Cauchy--Schwarz inequality in \(x\), \eqref{eq:bilt} and
\eqref{eq:Omega0}, we obtain
\begin{equation}\label{eq:premerge}
 h^2\sum_{j\in J_T}\abs{Y_j}\oless\ell_0\Bigl(\dens\Bigr)^{1/2}J
 \int_\RR\omega_T(t)^{1/2}A_T(t)\,dt .
\end{equation}

\textbf{Energy.}  Writing \(\omega_T^{1/2}A_T=(\omega_TA_T)^{1/2}A_T^{1/2}\)
and applying the Cauchy--Schwarz inequality in \(t\), we deduce that
\[
 \int_\RR\omega_T^{1/2}A_T\,dt
 \le\Bigl(\int_\RR\omega_T\,dt\Bigr)^{1/2}\Bigl(\sup_tA_T(t)\Bigr)^{1/2}
 \Bigl(\int_\RR A_T\,dt\Bigr)^{1/2},
\]
and \(\int_\RR\omega_T\,dt\lesssim\#J_T/\ell_0\lesssim\nu/\ell_0\).
Together with \eqref{eq:nu}, this gives
\begin{equation}\label{eq:mergeT}
 h^2\sum_{j\in J_T}\abs{Y_j}\oless\ell_0^{1/2}J
 \Bigl(\sup_tA_T(t)\Bigr)^{1/2}\Bigl(\int_\RR A_T\,dt\Bigr)^{1/2}.
\end{equation}
On the other hand, since \(\omega_T\lesssim\nu\), \eqref{eq:premerge} and
\eqref{eq:nu} also give
\begin{equation}\label{eq:mergeT2}
 h^2\sum_{j\in J_T}\abs{Y_j}\oless\ell_0J\int_\RR A_T(t)\,dt .
\end{equation}
To sum over the tubes, we use the following bounds, which are proved at
the end of the proof:
\begin{equation}\label{eq:locenergy}
 \sum_{T\in\TT}\sup_{t\in\RR}A_T(t)\oless R^{-1}\abs E\,\cI_q ,\qquad
 \sum_{T\in\TT}\int_\RR A_T(t)\,dt\oless R^{-1}\abs E .
\end{equation}
We sum \eqref{eq:mergeT} and \eqref{eq:mergeT2} over \(T\in\TT\), apply
the Cauchy--Schwarz inequality to the first sum, and use
\eqref{eq:locenergy}.  This gives
\[
 h^2\sum_{T\in\TT}\sum_{j\in J_T}\abs{Y_j}
 \oless\frac{J\abs E}R\,\min\bigl\{(\ell_0\,\cI_q)^{1/2},\ell_0\bigr\}.
\]
Summing over the \(O(\log R)\) relative positions of \(\tau'\), using
(S3) and \(\ell_0=R^\eps q\), and squaring, we obtain \eqref{eq:mergeE}.

\textbf{Case \(\alpha=R^{-1/2}\).}  We take
\(\tau'=\tau=\theta\), \(Y_j=T_j\) and
\(W_{Q,Q'}(x,t)=\widetilde S_{\theta,t}f_Q(x)\,\widetilde S_{\theta,t}f_{Q'}(x)\).
Then, on \(T\),
\[
 \abs{S_{\theta,j}f}^2\le\sum_{Q,Q'\in\cD_q(T)}\abs{W_{Q,Q'}(\cdot,t_j)}+O(R^{-N}),
\]
and \eqref{eq:merge1} and \eqref{eq:merge2} hold as before.  Instead of
\eqref{eq:bilt} and the Cauchy--Schwarz inequality in \(x\), we use the
bounds
\[\begin{gathered}
 \sup_{x \in T}\abs{W_{Q,Q'}(x,t)}\lesssim\abs T^{-1}
 \norm{w_T\widetilde S_{\theta^*,t}f_Q}_2\norm{w_T\widetilde S_{\theta^*,t}f_{Q'}}_2 ,\\
 \norm{\Omega_t}_1\lesssim\lambda\,\omega'_T(t),\qquad
 \omega'_T(t)=\sum_{j\in J_T}(1+\ell_0\abs{t-t_j})^{-N},
\end{gathered}\]
the first of which follows from the locally constant property of wave
packets: for \(u=f_Q\) and \(u=f_{Q'}\), we have
\(\sup_T\abs{\widetilde S_{\theta,t}u}\lesssim\abs T^{-1/2}\norm{w_T\widetilde S_{\theta^*,t}u}_2\).
Since
\(\omega'_T\lesssim\nu\) and \(\int\omega'_T\lesssim\nu/\ell_0\), \eqref{eq:nu} gives
\[
 h^2\sum_{j\in J_T}\abs{T_j} \oless\ell_0\,\dens\,J\int_\RR\omega'_TA_T\,dt
 \lesssim\ell_0^{1/2}J
 \Bigl(\sup_tA_T\Bigr)^{1/2}\Bigl(\int_\RR A_T\Bigr)^{1/2},
\]
which is \eqref{eq:mergeT}.  Similarly, \(\omega'_T\lesssim\nu\) and
\eqref{eq:nu} give \eqref{eq:mergeT2}.  We conclude as in the case
\(\alpha>R^{-1/2}\).

\textbf{Proof of \eqref{eq:locenergy}.}
Let \(T\in\TT_\tau\) and \(Q\in\cD_q(T)\).  By \eqref{eq:L2kernel} and Lemma~\ref{lem:kernel}, up to an error \(O(R^{-N})\),
\begin{equation}\label{S2K}
\sup_t\norm{w_T\widetilde S_{\tau^*,t}f_Q}_2^2 \lesssim\iint_{(E\cap Q\cap R^\eps T)^2}\sup_t\abs{K^\tau_t(y-z)}\,dy\,dz .
\end{equation}
To sum over \(\tau\), we show that, for every \(x\ne0\),
\begin{equation}\label{eq:kernelsum}
 \sum_\tau\sup_{1/8\le t\le8}\abs{K^\tau_t(x)}\lesssim
 \frac{\log R}R\Bigl[(1+\abs x)^{-1/2}+\min\{1,(\alpha\abs x)^{-1}\}\Bigr].
\end{equation}
Let \(\rho\sim\min\{\alpha\log R,1\}\) be as in the definition of
\(K^\tau_t\), let \(\omega_\tau\) be the arc of length \(\lesssim\rho\)
centred at \(e(\tau)\) supporting \(\abs{a_{\tau^*}}^2\) on \(\Sph\), and set
\[
 \varphi_\tau=\dist\bigl(\omega_\tau,\{\pm x/\abs x\}\bigr),
 \qquad
 \mathcal A_k=\{\tau:k\rho\le\varphi_\tau<(k+1)\rho\}.
\]
Only \(0\le k\lesssim\rho^{-1}\) occur.  Moreover, the centres \(e(\tau)\)
are \(\gtrsim\alpha\)-separated, so that
\(\#\mathcal A_k\lesssim\rho/\alpha\lesssim\log R\).  By
Lemma~\ref{lem:kernel}\,\textup{(i)} for \(k=0\) and \textup{(ii)} with
\(N=2\) for \(k\ge1\), we obtain
\[
 \sum_\tau\sup_t\abs{K^\tau_t(x)}
 \lesssim\frac{\log R}{R}
 \left[(1+\abs x)^{-1/2}
 +\rho\sum_{1\le k\lesssim\rho^{-1}}
 (1+k\rho^2\abs x)^{-2}\right].
\]
The last sum has \(\lesssim\rho^{-1}\) terms, each of which is at most
\(1\).  By integral comparison and \(\rho\gtrsim\alpha\),
\[\begin{aligned}
 \rho\sum_{1\le k\lesssim\rho^{-1}}(1+k\rho^2\abs x)^{-2}
 &\lesssim\min\Bigl\{1,\ \rho\int_0^\infty(1+u\rho^2\abs x)^{-2}\,du\Bigr\}\\
 &=\min\{1,(\rho\abs x)^{-1}\}
 \lesssim\min\{1,(\alpha\abs x)^{-1}\},
\end{aligned}\]
which proves \eqref{eq:kernelsum}.

Since a pair \((y,z)\) lies in \(R^\eps T\times R^\eps T\) for \(O(R^{2\eps})\) tubes \(T\in\TT_\tau\), \eqref{defAT}, \eqref{S2K}, and \eqref{eq:kernelsum} give
\[\begin{aligned}
 \sum_{T\in\TT}\sup_tA_T(t)
 &\oless\frac1R\sum_{Q\in\cD_q}\iint_{(E\cap Q)^2}
 \Bigl[(1+\abs{y-z})^{-1/2}+\min\{1,(\alpha\abs{y-z})^{-1}\}\Bigr]dy\,dz\\
 &\le\frac1R\sum_{Q\in\cD_q}\abs{E\cap Q}\,\cI_q .
\end{aligned}\]
This proves the first estimate in
\eqref{eq:locenergy}.

Finally, we prove the second estimate in \eqref{eq:locenergy}. By Plancherel's theorem,
\[\begin{aligned}
 \int_\RR\norm{\widetilde S_{\tau^*,t}f_Q}_2^2\,dt
 &\sim\int_{\RR^2}\abs{a_{\tau^*}(\xi)\chi(\abs\xi)\widehat{f_Q}(\xi)}^2
 \Bigl(\int_\RR\abs{a(R(t-\abs\xi))}^2dt\Bigr)d\xi\\
 &\sim R^{-1}\!\int\abs{a_{\tau^*}\chi\,\widehat{f_Q}}^2 .
\end{aligned}\]
Since the caps \(\tau^*\) overlap at most \(O(\log R)\) times, \eqref{defAT} implies
\[
 \sum_{T\in\TT}\int_\RR A_T(t)\,dt
 \oless R^{-1}\sum_{Q\in\cD_q}\norm{f_Q}_2^2\le R^{-1}\abs E .
\]
\end{proof}

\section{Finishing the proof}\label{sec:mainproof}
In this section we prove Proposition~\ref{prop:piece}.  In
Section~\ref{sec:incidence} we bound \(\abs F\) by counting squares in
tubes.  In Section~\ref{sec:proof} we combine this bound with
Proposition~\ref{prop:mergeE} at two scales.

\subsection{Counting squares in tubes}\label{sec:incidence}
The estimate \eqref{eq:mergeE} deteriorates as \(J\) grows, that is,
when each tube meets many squares.
On the other hand, a large family of tubes pointing in many different
directions cannot all meet many of the same squares. 

\begin{proposition}\label{prop:incidence}
Let \(q\in[1,2R]\) be a power of \(2\), and suppose
that \(\#\cD_q(T)\ge J\ge1\) for every \(T\in\TT\).
Then
\[
 \abs F\oless R^2\Bigl(\frac{\max\{\alpha R,q\}}q\Bigr)^2\frac {N_q(E)}{J^2}.
\]
\end{proposition}
Applying the lemma below with \(\ell_1\sim R^{1+\eps}\) and \(\ell_2\sim R^\eps\max\{\alpha R,q\}\) yields Proposition~\ref{prop:incidence}.
\begin{lemma}\label{lem:cordoba}
Let \(0<\ell_2\le\ell_1\).  Let \(\{\rho_T\}_{T\in\mathcal S}\) be a finite
family of rectangles of dimensions \(\ell_1\times\ell_2\), and let \(Z_T\subset\rho_T\) be
finitely overlapping measurable sets.  Let \(A\subset\RR^2\) be
measurable and \(\gamma>0\) with
\(\abs{A\cap\rho_T}\ge\gamma\abs{\rho_T}\) for every
\(T\in\mathcal S\).  Then
\[
 \sum_{T\in\mathcal S}\abs{Z_T}\lesssim\log(2\ell_1/\ell_2)\,\gamma^{-2}\abs A .
\]
\end{lemma}
This lemma is an immediate consequence of Córdoba’s \(L^2\) estimate \cite[Proposition~1.2]{Cor77} for the planar Nikodym maximal function. We include a short proof for completeness.
\begin{proof}[Proof of Lemma~\ref{lem:cordoba}]
Let \(c_T=\abs{Z_T}/\abs{\rho_T}\).  Then
\[\begin{gathered}
 \gamma\sum_T\abs{Z_T}\le\sum_Tc_T\abs{A\cap\rho_T}=\int_A \sum_Tc_T\ind_{\rho_T}
 \le\abs A^{1/2}\norm {\sum_Tc_T\ind_{\rho_T}}_2 ,\\
 \norm {\sum_T c_T\ind_{\rho_T}}_2^2=\sum_Tc_T\sum_{T'}c_{T'}\abs{\rho_T\cap\rho_{T'}}.
\end{gathered}\]
We claim that for every \(T\)
\begin{equation}\label{eq:cordobaclaim}
 \sum_{T'}c_{T'}\abs{\rho_T\cap\rho_{T'}}\lesssim\log(2\ell_1/\ell_2)\,\ell_1\ell_2 .
\end{equation}
Then the lemma follows.

To prove \eqref{eq:cordobaclaim}, fix \(T\).  For each \(T'\) with
\(\rho_{T'}\cap\rho_T\ne\emptyset\), let \(\varphi\in[0,\pi/2]\) denote
the angle between the long sides of \(\rho_T\) and \(\rho_{T'}\).  We
divide these \(T'\) into classes: \(T'\) belongs to class \(0\) if
\(\varphi<\ell_2/\ell_1\), and to class \(k\ge1\) if
\(2^{k-1}\ell_2/\ell_1\le\varphi<2^k\ell_2/\ell_1\).  There are
\(O(\log(2\ell_1/\ell_2))\) non-empty classes.  For \(T'\) in class \(k\),
\[
\abs{\rho_T\cap\rho_{T'}}\lesssim\min\{\ell_1\ell_2,\ell_2^2/\varphi\}
\lesssim2^{-k}\ell_1\ell_2,
\]
and hence 
\[
c_{T'}\abs{\rho_T\cap\rho_{T'}}\lesssim2^{-k}\abs{Z_{T'}}.
\]
On the other hand, the rectangles \(\rho_{T'}\) of class \(k\) are all
contained in a rectangle of dimensions
\(\lesssim\ell_1\times2^k\ell_2\) concentric with \(\rho_T\), and since
the sets \(Z_{T'}\subset\rho_{T'}\) are finitely overlapping,
\[
\sum_{T'\text{ in class }k}\abs{Z_{T'}}\lesssim2^k\ell_1\ell_2.
\]
Consequently, each class contributes \(\lesssim\ell_1\ell_2\) to the
left-hand side of \eqref{eq:cordobaclaim}, which proves the claim.
\end{proof}

\subsection{Combining the estimates}\label{sec:proof}
We now prove Proposition~\ref{prop:piece} by combining
Proposition~\ref{prop:mergeE} with Proposition~\ref{prop:incidence}.

\textbf{The local energy integral.}  Let
\begin{equation} \label{DEFphi}
    \Phi(s)=(1+s)^{-1/2}+\min\{1,(\alpha s)^{-1}\}
\end{equation}
denote the integrand in \eqref{eq:Iq}.  This function is decreasing, \(\Phi\lesssim1\), and \(\Phi(r_{l-1})\lesssim R^{1/m}\Phi(r_l)\) for \(1\le l\le m\).  We claim that
\begin{equation}\label{eq:shells}
 \cI_{r_i}\lesssim R^{1/m}\abs E\max_{0\le l\le i}\frac{\Phi(r_l)}{N_l},
 \qquad0\le i\le m .
\end{equation}
Indeed, for \(y\in\RR^2\) we decompose \(E\cap B(y,2r_i)\) into the part
in the ball \(\abs{y-z}<r_0=1\), the parts in the shells
\(r_{l-1}\le\abs{y-z}<r_l\), \(1\le l\le i\), and the remaining part,
which is contained in \(O(1)\) squares of \(\cD_{r_i}\).  By
\eqref{eq:Uball} and \eqref{eq:uniform}, these parts have measure
\(\lesssim\abs E/N_0\), \(\lesssim\abs E/N_l\) and \(\lesssim\abs E/N_i\),
respectively, and on them the integrand is
\(\lesssim\Phi(r_0)\), at most 
\[
\Phi(r_{l-1})\lesssim R^{1/m}\Phi(r_l)
\]
and at most \(\Phi(r_i)\), respectively.

\textbf{The dominant distance.}  Let \(k\) be the smallest index with
\(r_k\ge\alpha R\), and put \(\bar r=r_k\). Let \(i_0\) be the smallest index with
\(r_{i_0}\ge\alpha^{-1}\).  Since \(\alpha^{-1}\le\alpha R\), we have
\(i_0\le k\).  If \(i_0\ge1\), then \eqref{eq:Nmono} gives
\begin{equation} \label{smallL}
    \Phi(r_l)/N_l\lesssim1/N_{i_0-1}, \qquad \forall l<i_0. 
\end{equation}
Since \(\alpha r_{i_0}\lesssim R^{1/m}\), \eqref{DEFphi} and \eqref{eq:Nmono} give 
\[
\Phi(r_{i_0})/N_{i_0}\gtrsim R^{-1/m}/N_{i_0-1}.
\] 
 Combining this with \eqref{smallL}, we have
 \[
 \Phi(r_l)/N_l \lesssim R^{1/m} \Phi(r_{i_0})/N_{i_0}, \qquad \forall l<i_0.
 \]
 By \eqref{eq:shells}, for \(i_0\le i\le k\), 
 \[
 \cI_{r_i}\lesssim R^{2/m}\abs E\max_{i_0\le l\le k}\frac{\Phi(r_l)}{N_l}.
 \]
 Let \(i_*\in[i_0,k]\) be an index at which the latter maximum is attained, put \(r=r_{i_*}\), and write \(N_r=N_{i_*}\) and \(N_{\bar r}=N_k\).  Then \(\alpha^{-1}\le r\le\bar r\), and
\begin{equation}\label{eq:IqB}
 \cI_r+\cI_{\bar r}\lesssim R^{2/m}\,\frac{\Phi(r)}{N_r}\,\abs E .
\end{equation}

\textbf{Estimates on two scales.} Since \(1\le\#\cD_{\bar r}(T)\le R^C\), the number \(\#\cD_{\bar r}(T)\) lies in one of \(O(\log R)\) dyadic intervals.
Pigeonholing the tubes, we may therefore assume that
\(\#\cD_{\bar r}(T)\sim J\) for every
\(T\in\TT\) and some \(J\ge1\).  Every square \(Q\in\cD_r(T)\) is contained
in a square of \(\cD_{\bar r}(T)\), and hence, by
\eqref{eq:children},
\[
 \#\cD_r(T)\lesssim\frac{N_r}{N_{\bar r}}\,\#\cD_{\bar r}(T)
 \lesssim\frac{N_r}{N_{\bar r}}\,J
\]
for every \(T\in\TT\).  Applying
Proposition~\ref{prop:mergeE} at the scales \(q=\bar r\) and \(q=r\),
together with \eqref{eq:IqB}, we obtain
\begin{align}
 \bigl(h^2\abs F\bigr)^2&\oless R^{2/m}\,\frac{\bar r\,J^2}{R^2}\,
 \frac{\Phi(r)}{N_r}\,\abs E^3,\label{eq:B1}\\
 \bigl(h^2\abs F\bigr)^2&\oless R^{2/m}\,\frac{r\,J^2}{R^2}
 \Bigl(\frac{N_r}{N_{\bar r}}\Bigr)^2\frac{\Phi(r)}{N_r}\,\abs E^3 .\label{eq:B2}
\end{align}
By Proposition~\ref{prop:incidence} at the scale \(q=\bar r\), and since
\(\max\{\alpha R,\bar r\}=\bar r\), we have
\begin{equation}\label{eq:B3}
 \abs F\oless R^2\,\frac{N_{\bar r}}{J^2}.
\end{equation}

\textbf{Interpolation.} From \(\eqref{eq:B1}\times\eqref{eq:B2}\times\eqref{eq:B3}^2\), we obtain
\[
 h^8\abs F^6\oless R^{4/m}\,\bar r\,r\,\Phi(r)^2\abs E^6 .
\]
Since \(r\ge\alpha^{-1}\ge1\), \eqref{DEFphi} gives
\[
\Phi(r)\le r^{-1/2}+(\alpha r)^{-1}, \qquad r\Phi(r)^2\lesssim1+(\alpha^2r)^{-1}\lesssim\alpha^{-1}.
\] 
Together with
\(\bar r\lesssim R^{1/m}\alpha R\), we have
\[
h^4\abs F^3\oless R^{1/2+3/m}\abs E^3.
\] 
This proves Proposition~\ref{prop:piece}.

\section{Further discussion}\label{sec:conj}

In the setting of
Proposition~\ref{prop:piece}, the estimate corresponding to Conjecture~\ref{conj:tao} is
\begin{equation}\label{eq:endpoint}
 h^3\abs F^2\lesssim_{m,\eps}R^{\eps+C/m}\abs E^2.
\end{equation}
In this section we prove \eqref{eq:endpoint} for the narrow points, and we state a conjecture for the broad points.
We keep the setting and the notation of Section~\ref{sec:proof}.

\begin{proposition}\label{prop:L3}
We have
\begin{equation}\label{eq:L3}
 h^3\abs F\oless\frac{\alpha\bar r}{R^2}\cdot\frac{J^2\abs E^2}{N_{\bar r}} ,
\end{equation}
and hence
\begin{equation}\label{eq:L3b}
 h^3\abs F^2\oless\alpha\bar r\,\abs E^2\lesssim R^{1/m}\,\alpha^2R\,\abs E^2 .
\end{equation}
Thus, \eqref{eq:endpoint} holds in the narrow case.
\end{proposition}

\begin{proof}
For each tube \(T\) selected in Section~\ref{sec:proof}, (S4) gives
\[
h\oless\frac\alpha R\abs{E\cap R^\eps T}.
\]  
The set
\(E\cap R^\eps T\) is covered by the squares of \(\cD_{\bar r}(T)\), of which
there are \(\lesssim J\), and each of them satisfies
\(\abs{E\cap Q}\lesssim\abs E/N_{\bar r}\) by \eqref{eq:uniform}.  Hence
\begin{equation}\label{eq:sup}
 h\oless\frac\alpha R\cdot\frac{J\abs E}{N_{\bar r}} .
\end{equation}

By Proposition~\ref{prop:mergeE},
\begin{equation}\label{eq:L2}
 h^2\abs F\oless\frac{\bar rJ}R\,\abs E .
\end{equation}
The product of \eqref{eq:sup} and \eqref{eq:L2} is \eqref{eq:L3}, and
multiplying \eqref{eq:L3} by \eqref{eq:B3} yields \eqref{eq:L3b}.
\end{proof}

The factor \(\alpha^2R\) in \eqref{eq:L3b} arises because we do not fully exploit angular orthogonality. We propose the following conjecture on angular orthogonality,
which would imply Conjecture~\ref{conj:tao}.

\begin{conjecture}\label{conj:L3}
For
\(R^{-1/2}<\alpha\le1\),
\begin{equation}\label{eq:L3conj}
 h^3\abs F\lesssim_{m,\eps} R^{\eps+C/m}\,\frac{J^2\abs E^2}{R^2N_{\bar r}} .
\end{equation}
\end{conjecture}

We describe two families of examples.  Let \(a\) be a non-negative
function, not identically zero, supported in \([-\frac14,\frac14]\).

\textbf{Narrow points.}  Let \(1\le W\le cR^{1/2}\) for a small constant
\(c\), let \(E_W=[0,R^{1/2}W]\times[0,W]\), and let
\[
f_W(y)=e^{iy_1}\ind_{E_W}(y).
\]  
Let \(x=\abs x(\cos\varphi,\sin\varphi)\)
with \(R/2\le\abs x\le R\) and \(\abs\varphi\le c/W\), and let
\(t=1/\cos\varphi\).  For \(1\le\abs z\le4R\), the method of stationary phase
shows that \(K_{t,R}(z)\) is, to leading order, a sum of two terms
\[
R^{-1}\abs z^{-1/2}A_\pm(z,t)\,e^{\pm it\abs z}
\] with bounded
amplitudes \(A_\pm\).  Writing \(\omega=(\cos\varphi,\sin\varphi)\), we have
\(y\cdot\omega^\perp\lesssim cR^{1/2}\) for
\(y\in E_W\).  Hence
\[
 t\abs{x-y}+y_1
 =t\abs x-y_2\tan\varphi+O(c^2)
 =t\abs x+O(c).
\]
Since \(a\) is non-negative and supported in
\([-1/4,1/4]\), the amplitude \(A_+(x-y,t)\) has modulus
comparable to \(1\), and it varies by \(O(c)\) for \(y\in E_W\).  The term
with the opposite phase contributes \(O(R^{-3/2}W)\)
by integration by parts in \(y_1\).  It follows that
\[
 S_{t,R}f_W(x)
 \sim R^{-3/2}\abs{E_W}=\frac{W^2}R,
\]
so that 
\[h\sim W^2/R, \qquad \abs F\sim R^2/W, \qquad \abs{E_W}=R^{1/2}W^2.\]
Moreover, since
\[\angle(x-y,\omega)\lesssim cR^{-1/2}, \qquad \forall y\in E_W,\]
Lemma~\ref{lem:kernel}\,(ii)
shows that the main contribution comes from  \(O(1)\) caps of length \(R^{-1/2}\). Thus these points are narrow, and
\(h^3\abs F^2\sim\abs{E_W}^2\).
Consequently, apart from the factor \(R^{\eps+C/m}\),
the estimate \eqref{eq:endpoint} is sharp for every
\(W\) in this range.  For \(W=1\) this is the example of Tao
\cite{Tao98}, and for \(W\sim R^{1/2}\) it is a Knapp example.

\textbf{Broad points.}  Let
\(L=\lceil10\log\log R\rceil+1\) and
\(C_0R^{-1/2}\le\alpha\le c_0/L\), where \(C_0\)
is sufficiently large and \(c_0\) sufficiently small.
Choose \(L\) distinct \(\alpha\)-caps
\(\tau_1,\dots,\tau_L\subset\tau_1^*\) whose centres
\(e_1,\dots,e_L\) satisfy 
\[
\angle(e_i,e_j)\sim\abs{i-j}\alpha.
\] 
For a small constant \(c>0\), let
\[
 P_i=\left\{y:
 R/4\le y\cdot e_i\le R/2,\quad
 \abs{y\cdot e_i^\perp}\le cR^{1/2}\right\},
\]
and let \(\psi_i\) be smooth bump functions adapted to
\(P_i\), with \(0\le\psi_i\le\ind_{P_i}\).
Put
\[
 f_i(y)=e^{iy\cdot e_i}\psi_i(y),\qquad
 f=\sum_{i=1}^L\varepsilon_i f_i,\qquad
 E=\bigcup_{i=1}^L P_i,
\]
where \(\varepsilon_i\in\{-1,1\}\) will be chosen below.
Since the rectangles \(P_i\) are pairwise disjoint,
\(\abs f\le\ind_E\).

Let
\[
 \Omega=\left\{x:
 \abs{x\cdot e_1}\le\frac{cR^{1/2}}{L\alpha},\quad
 \abs{x\cdot e_1^\perp}\le cR^{1/2}\right\}.
\]
For \(x\in\Omega\) and \(y\in P_i\) we have
\[
y\cdot e_i-\abs{x-y}=x\cdot e_i+O(c^2),
\] 
and the stationary phase argument above gives \(S_{1,R}f_i\sim1\) on \(\Omega\).  Since \(\widehat{f_j}\) is concentrated within distance \(O(R^{-1/2})\) of \(e_j\) and \(\alpha\ge C_0R^{-1/2}\), we also have
\[
S_{\tau_i,1}f=\varepsilon_iS_{1,R}f_i+O(C_0^{-1}) \qquad \text{for } x\in \Omega.
\]
Taking \(C_0\) sufficiently large, we obtain \(S_{\tau_i,1}f\sim1\) on
\(\Omega\) for every \(i\) and every choice of signs.

We now choose the signs independently at random.  By Khintchine's
inequality, for every \(x\in\Omega\) we have
\[\mathbb E\abs{S_{1,R}f(x)}^2\sim L,\qquad \mathbb E\abs{S_{1,R}f(x)}^4\lesssim L^2.\]
The Paley--Zygmund inequality and Fubini's theorem therefore give a
choice of signs and a set \(F\subset\Omega\) with
\(\abs F\sim\abs\Omega\) on which \(S_{1,R}f\gtrsim L^{1/2}\).  Since
\(S_{1,R}f\lesssim L\) and \(L\sim\log\log R\), every point of \(F\) is
\(\alpha\)-broad, with \(\tau=\tau_1\) and \(\tau'=\tau_2,\dots,\tau_L\).

In this example
\[
 h\sim L^{1/2},\qquad
 \abs F\sim\frac R{L\alpha},\qquad
 \abs E\sim LR^{3/2},\qquad
 J\le N_{\bar r}\lesssim\frac{LR}{\bar r} ,
\]
where the last bound holds because \(\bar r\ge\alpha R\ge R^{1/2}\).  Hence
\(h^3\abs F\sim L^{1/2}R/\alpha\), while the right-hand side of
\eqref{eq:L3conj} without the factor \(R^{\eps+C/m}\) is at most
\[
N_{\bar r}\abs E^2/R^2\lesssim L^3R^2/\bar r\le L^3R/\alpha.
\]  
Thus the estimate of Conjecture~\ref{conj:L3} is sharp.

\section*{AI Declaration}
This project originated from F.~Guo's proof of
Conjecture~1.3 in \cite{GW}, an improved
weighted decoupling inequality in the plane.
Following the approach of Li--Wu~\cite{LW20} and
Gan--Wu~\cite{GW}, X.~Wang used this inequality
to establish the boundedness of \(T^\lambda_*\) on
\(L^{10/7}(\RR^2)\) for \(\lambda>7/60\).

X.~Wang then consulted GPT-6.2 Astra about possible
improvements. GPT-6.2 Astra proposed an argument
that avoids decoupling by exploiting local constancy
in the radial direction (Section~\ref{sec:locconst})
to merge nearby radii (Section~\ref{sec:mergeest}).
This led to an improvement from \(7/60\) to \(1/10\)
at \(p=10/7\). He subsequently suggested using the bilinear argument of Li--Wu \cite{LW26}, which exploits angular orthogonality, to establish Lemma~\ref{lem:bilinear} and thereby obtain the gain in \eqref{bilineargain}. He also suggested using C\'ordoba's \(L^2\) estimate for the planar Nikodym 
maximal function to compensate for the loss incurred in summing over
the squares (Section~\ref{sec:incidence}).
Believing that interpolating between estimates at
different scales could improve the final bound,
he asked GPT-6.2 Astra to optimize the exponents
numerically along these lines.  GPT-6.2 Astra found
that just two scales sufficed to attain the optimal
exponent in Theorem~\ref{thm:global} (see Section~\ref{sec:proof}).
The two examples in Section~\ref{sec:conj} were
constructed by Claude Fable 5.2 and subsequently
corrected by GPT-6.3 Astra.

Claude Opus 5.5 was used to organize the resulting argument into detailed working notes for the authors to review. The authors decided on the structure of the manuscript and the specific content of each part, while the sentences themselves were mainly drafted by Claude Opus 5.5. After reading the drafts, the authors either instructed Claude Opus 5.5 to revise them or made the revisions themselves.

\end{document}